\documentclass[11pt]{article}

\usepackage{amsmath}
\usepackage{amssymb,bbm}
\usepackage{mathabx}
 \usepackage{IEEEtrantools}
\usepackage{mathtools}

\usepackage{mathrsfs}
\usepackage{url}
\usepackage{hyperref}
\usepackage{xcolor}
\usepackage{color}

\usepackage{tikz-cd}

\usepackage{authblk}

\usepackage{multirow}

\usepackage{cases}

\usetikzlibrary{arrows,decorations.markings}
 \usetikzlibrary{fit,matrix}

\newcommand{\mychi}{\raisebox{.4ex}[1ex][0.5ex]{$\chi$}}

\newcommand{\prf}{\noindent{\it Proof\/}: }

\def \qed { \mbox{}\hfill
$\Box$\vspace{1ex}}

\newtheorem{dfn}{Definition}[section]
\newtheorem{thm}[dfn]{Theorem}
\newtheorem{theorem}[dfn]{Theorem}
\newtheorem{lmma}[dfn]{Lemma}
\newtheorem{lemma}[dfn]{Lemma}
\newtheorem{ppsn}[dfn]{Proposition}
\newtheorem{proposition}[dfn]{Proposition}
\newtheorem{crlre}[dfn]{Corollary}

\newtheorem{xmpl}[dfn]{Example}

\newtheorem{rmrk}[dfn]{Remark}
\newtheorem{remark}[dfn]{Remark}
\newtheorem{xrcs}[dfn]{Exercise}

\newcommand{\bdfn}{\begin{dfn}\rm}
\newcommand{\bthm}{\begin{thm}}
\newcommand{\blmma}{\begin{lmma}}
\newcommand{\bppsn}{\begin{ppsn}}
\newcommand{\bcrlre}{\begin{crlre}}
\newcommand{\bxmpl}{\begin{xmpl}}
\newcommand{\brmrk}{\begin{rmrk}\rm}
\newcommand{\bxrcs}{\begin{xrcs}\rm\footnotesize}

\newcommand{\edfn}{\end{dfn}}
\newcommand{\ethm}{\end{thm}}
\newcommand{\elmma}{\end{lmma}}
\newcommand{\eppsn}{\end{ppsn}}
\newcommand{\ecrlre}{\end{crlre}}
\newcommand{\exmpl}{\end{xmpl}}
\newcommand{\ermrk}{\end{rmrk}}
\newcommand{\exrcs}{\end{xrcs}}

\begin{document}
\author[1]{\sc Manabendra Giri\thanks{manabgiri18r@isid.ac.in, manabendra991@gmail.com}}
\title{GP-Crystallization of ${U}_{q,\mathbbm{1}}(n)$, ${U}_{q,\Theta}(3)$}
\maketitle
 \begin{abstract} 
  The crystallization of quantum groups provides a framework for studying the limiting structures of quantized function algebras as the deformation parameter tends to zero. In this paper, we investigate the crystallization of quantum unitary groups, focusing on both the standard quantum unitary group $U_q(n)$ and its multiparameter deformation $U_{q,\Theta}(3)$.
  
  For the standard quantum unitary group, we study the limiting behaviour of its irreducible representations as $q\to 0^+$. By establishing the existence of suitable operator-norm limits of the matrix generators, we obtain the defining relations of the crystallized $C^*$-algebra $C(U_0(n))$. We further describe its irreducible representations in terms of the corresponding representations of $C(SU_0(n+1))$ and establish that $C(U_0(n))$ is a type-I $C^*$-algebra. We also construct a comultiplication and counit on this algebra, making it a $C^*$-bialgebra, and show that the resulting structure does not satisfy the axioms of a compact quantum group.
  
  We then consider the multiparameter quantum unitary group $U_{q,\Theta}(3)$. We investigate the limiting relations arising from the deformation and derive commutation relations involving the phase parameters. These relations provide the algebraic framework for studying the crystallized structure of the multiparameter quantum unitary group.
  
  Our results extend the study of crystallization of quantized function algebras of type $A$ to quantum unitary groups and provide a starting point for understanding how multiparameter deformations influence the algebraic structure at the crystallization limit.
 \end{abstract}
{\bf AMS Subject Classification No.:}
17B37, 
20G42, 
46L67, 
\\

 \tableofcontents
 \section{Introduction}
The theory of quantum groups provides a rich framework for studying noncommutative deformations of classical Lie groups and their associated function algebras. Since the foundational works of Drinfeld and Jimbo, quantum groups have played an important role in representation theory, operator algebras, mathematical physics, and noncommutative geometry. Among the various constructions of quantum groups, the quantized function algebras associated with compact Lie groups are particularly important because they admit natural $C^*$-algebraic completions and possess structures analogous to those of classical compact groups.

A fundamental feature of these quantum groups is the presence of a deformation parameter $q$. For $0<q<1$, the corresponding quantized function algebras exhibit noncommutative relations that deform the classical commutative function algebras obtained at $q=1$. Another interesting regime arises when the deformation parameter approaches zero. The limiting structures obtained in this regime are commonly referred to as crystallizations of quantum groups. In contrast to the classical limit at $q=1$, the limit at $q=0$ often produces highly noncommutative algebras with distinctive algebraic and operator-theoretic properties.

The crystallization of quantized function algebras has been investigated in several settings. In particular, the crystallization of the quantized function algebras associated with the special unitary groups $SU_q(n+1)$ has been studied in \cite{giripal22,giripal24}. These works reveal that the limiting algebras possess interesting representation-theoretic and $C^*$-algebraic structures. In particular, the irreducible representations of the crystallized algebras can be described through suitable limits of the irreducible representations of the corresponding quantum groups.

The purpose of this paper is to investigate the crystallization of quantum unitary groups. We first consider the standard quantum unitary group $U_q(n)$, whose quantized function algebra is generated by the entries of an $n\times n$ quantum matrix together with the inverse of its quantum determinant. The standard quantum unitary group admits a natural quantum group homomorphism from $SU_q(n+1)$, obtained by restricting the fundamental corepresentation to a suitable block matrix form. This relationship provides an effective way to study its irreducible representations.

More precisely, using the known classification of irreducible representations of $C(SU_q(n+1))$, we obtain a complete description of the irreducible representations of $C(U_q(n))$. These representations are parametrized by elements of the torus $(S^1)^n$ and reduced words in the symmetric group $\mathscr{S}_n$. This representation-theoretic description plays a crucial role in establishing the existence of the crystallization limits.

For an irreducible representation $\pi$ of $C(U_q(n))$, we investigate the operator-norm limits of the matrix generators as $q\to 0^+$. A suitable rescaling is necessary for the generators lying above the diagonal. In particular, we consider the limiting operators
\[
Z_{i,j}^{\pi}
=
\begin{cases}
	\displaystyle\lim_{q\to0^+}\pi(u_{i,j}(q)),
	& i\geq j,\\[6pt]
	\displaystyle\lim_{q\to0^+}(-q)^{i-j}
	\pi(u_{i,j}(q)),
	& i<j.
\end{cases}
\]
We establish the existence of these limits and derive the algebraic relations satisfied by the resulting operators. These relations include vanishing conditions, commutation relations, and additional relations arising when the indices satisfy certain adjacency conditions.

Using these limiting relations, we construct the crystallized $C^*$-algebra $C(U_0(n))$. We show that the limiting representations associated with the parameters in $(S^1)^n$ and the reduced words in $\mathscr{S}_n$ provide a complete description of its irreducible representations. In particular, the resulting $C^*$-algebra is of type I.

An important question is whether the crystallized algebra retains the structure of a compact quantum group. We address this question by constructing a comultiplication and a counit on $C(U_0(n))$. The resulting structure satisfies the axioms of a $C^*$-bialgebra. However, we show that it is not a compact quantum group. Thus, although the comultiplication survives the crystallization process, the compact quantum group structure does not.

In the second part of the paper, we turn our attention to multiparameter quantum unitary groups. Multiparameter deformations introduce additional complex phase factors into the defining relations of the quantum matrix generators. These parameters provide a more general deformation framework than the standard one-parameter setting. We focus on the three-dimensional case $U_{q,\Theta}(3)$ and investigate how the additional deformation parameters affect the crystallization process.

We first consider the defining relations of the multiparameter quantum unitary group and establish the existence of suitable operator-norm limits of its generators in irreducible representations. By examining the limiting forms of the commutation relations, we obtain relations involving the phase parameters $\theta_{i,j}$. In particular, the resulting relations reflect the interaction between the index structure of the matrix generators and the multiparameter deformation.

The analysis of $U_{q,\Theta}(3)$ therefore provides a first step towards understanding the crystallization of multiparameter quantum unitary groups. It also raises interesting questions concerning the dependence of the limiting algebraic structures on the deformation parameters and the extent to which the representation-theoretic properties of the one-parameter case persist in the multiparameter setting.

The paper is organized as follows. In the first section, we recall the defining relations and representation theory of the standard quantum unitary group $U_q(n)$. We then investigate the existence of the crystallization limits and derive the defining relations of $C(U_0(n))$. Subsequently, we study its irreducible representations and establish its type-I $C^*$-algebra structure. We also construct the associated $C^*$-bialgebra structure and show that it is not a compact quantum group. Finally, we investigate the multiparameter quantum unitary group $U_{q,\Theta}(3)$ and derive the relations governing its crystallization.
  \section{Irreducible representations of $C(\mathcal{U}_q(n))$}
We will start by recalling a few facts on the compact matrix pseudogroups {$(C({\rm U}_{q,\mathbbm{1}}(n)),\Delta_q)$}. For details, we refer the reader to (\cite{Koe-1991aa}).
Let $\mathcal{O}({\rm U}_{q,\mathbbm{1}}(n))$ is the unital-algebra generated by $\{u_{i,j}~:~1\leq i,j\leq n\}\cup\{\mathscr{D}_q^{-1}\}$ such that

{\allowdisplaybreaks
	\begin{IEEEeqnarray}{rCll}
	 u_{i,j}u_{i,l} &=& qu_{i,l}u_{i,j} &
	  \text{if }j<l,\label{eq:comm-t1}\\
	 u_{i,j}u_{k,j} &=& q u_{k,j}u_{i,j} &
	  \text{if }i<k,\label{eq:comm-t2}\\
	 u_{i,j}u_{k,l} &=& u_{k,l}u_{i,j}
   & \text{if }i<k\text{ and }j>l,\label{eq:comm-t3}\\
	 u_{i,j}u_{k,l} - u_{k,l}u_{i,j} &=& (q-q^{-1})u_{i,l}u_{k,j}
	  \quad &\text{if }i<k\text{ and }j<l.\label{eq:comm-t4}\\
	  u_{i,j}\mathscr{D}_q^{-1}&=&\mathscr{D}_q^{-1}u_{i,j}, &\label{eq:comm-t5}\\
	  1&=&\mathscr{D}_q^{-1}\left[ \sum_{\sigma\in\mathscr{S}_{n}}(-q)^{\ell(\sigma)}
	  u_{1,\sigma(1)}u_{2,\sigma(2)}\dots u_{n,\sigma(n)} \right], &\label{eq:comm-t6}
\end{IEEEeqnarray}
}

Now we have involution on $\mathcal{O}({\rm U}_q(n))$ such that
{\allowdisplaybreaks
	\begin{IEEEeqnarray}{rCll}
	u_{i,j}^*&=&(-q)^{j-i}\mathscr{D}_q^{-1}\left[\sum_{\sigma\in\mathscr{S}_{n-1}}(-q)^{\ell(\sigma)}
	u_{1,\widetilde{\sigma_j}(1)}u_{2,\widetilde{\sigma_j}(2)}\dots u_{i-1,\widetilde{\sigma_j}(i-1)}u_{i+1,\widetilde{\sigma_j}(i)}\dots u_{n,\widetilde{\sigma_j}(n-1)} \right], \label{eq:comm-t7}\\
	(\mathscr{D}_q^{-1})^*&=&\left[ \sum_{\sigma\in\mathscr{S}_{n}}(-q)^{\ell(\sigma)} u_{1,\sigma(1)}u_{2,\sigma(2)}\dots u_{n,\sigma(n)}
	\right] , \label{eq:comm-t8} 
	\end{IEEEeqnarray}
}
where $\widetilde{\sigma_j}(k)=\left\{\begin{matrix} \sigma(k)&\text{ if }\sigma(k) < j\\ \sigma(k)+1&\text{ if }\sigma(k) \geq j\end{matrix} \right.$

Here $C({\rm U}_q(n))$ is the unital universal $C^*$-algebra generated by $\{u_{i,j}~:~1\leq i,j\leq n\}\cup\{\mathscr{D}_q^{-1}\}$ satisfying the relations \ref{eq:comm-t1} -- \ref{eq:comm-t8}. Here $\mathcal{O}({\rm U}_q(n))$ is dense in $C({\rm U}_q(n))$. Also $\mathcal{O}({\rm U}_q(n))$ is a Hopf-*-algebra with the comultiplication $\Delta_q$, counit $\varepsilon$ and antipode $S$ such that 
{\allowdisplaybreaks
	\begin{IEEEeqnarray}{rCll}
	\Delta_q(u_{i,j}) &=& \sum_k u_{i,k}\otimes u_{k,j}, &
	\label{eq:comm-t9}\\
	\Delta_q(\mathscr{D}_q^{-1}) &=& \mathscr{D}_q^{-1}\otimes \mathscr{D}_q^{-1}, &
	\label{eq:comm-t10}\\
	\varepsilon(u_{i,j}) &=& \delta_{i,j}, &
	\label{eq:comm-t11}\\
	\varepsilon(\mathscr{D}_q^{-1}) &=& 1, &
	\label{eq:comm-t12}\\
	S(u_{i,j}) &=& u_{j,i}^*, &
	\label{eq:comm-t13}\\
	S(\mathscr{D}_q^{-1}) &=& (\mathscr{D}_q^{-1})^*, &
	\label{eq:comm-t14}
	\end{IEEEeqnarray}
}
We also know that $C({\rm U}_{q,\mathbbm{1}}(n))$ is a type-I $C^*$-algebra. Here we see that $\mathscr{D}_q^{-1}$ is a unitary central element. 

 Consider the matrix
 \begin{align}W=\begin{pmatrix}\mathscr{D}_q^{-1}&0&0&\cdots&0\\0&u_{1,1}&u_{1,2}&\cdots&u_{1,n}\\0&u_{2,1}&u_{2,2}&\cdots&u_{2,n}\\\vdots&\vdots&\vdots&\ddots&\vdots \\0&u_{n,1}&u_{n,2}&\cdots&u_{n,n}\end{pmatrix}.\end{align}
 
Then $(C({\rm U}_{q,\mathbbm{1}}(n)),W)$ is a compact matrix pseudogroup.

Now we will state some commutation relations in $C({\rm U}_{q,\mathbbm{1}}(n))$ concerning $u_{i,j}$ and $u_{r,s}^*$. This yields

{\allowdisplaybreaks
	\begin{IEEEeqnarray}{rCll}
	\sum_{k=1}^nu_{i,k}u_{j,k}^* &=& \delta_{i,j}, &
	\label{eq:comm-t15}\\
	\sum_{k=1}^nu_{k,i}^*u_{k,j} &=& \delta_{i,j}, &
	\label{eq:comm-t16}\\
	u_{i,j}u_{r,s}^* &=& u_{r,s}^*u_{i,j}, &\text{ if }r\neq i,~s\neq j \label{eq:comm-t17}\\
	u_{i,j}u_{r,j}^* &=& qu_{r,j}^*u_{i,j}+(q^2-1)\sum_{k=1}^{j-1}u_{i,k}u_{r,k}^*, &\text{ if }r\neq i\label{eq:comm-t18}\\
	u_{i,s}^*u_{i,j}   &=& qu_{i,j}u_{i,s}^*+(q^2-1)\sum_{k=i+1}^{n}u_{k,s}^*u_{k,j}, &\text{ if }j\neq s\label{eq:comm-t19}\\
	u_{i,j}^*u_{i,j}   &=& u_{i,j}u_{i,j}^*+(q^2-1)\sum_{k=i+1}^{n}u_{k,j}^*u_{k,j}+(q^2-1)\sum_{k=1}^{i-1}u_{i,k}u_{i,k}^*. &
	\label{eq:comm-t20}
	\end{IEEEeqnarray}
}

Let recall a few facts on the compact matrix pseudogroups {$(C({\rm SU}_q(n+1)),\Delta_q)$}. Let $\mathcal{O}({\rm SU}_q(n+1))$ is the unital-*-algebra generated by $\{u_{i,j}:1\leq i,j\leq n+1\}$ satisfying  \ref{eq:comm-t1}--\ref{eq:comm-t4} along with the following relations
{\allowdisplaybreaks
	\begin{IEEEeqnarray}{rCll}
	1&=&\sum_{\sigma\in\mathscr{S}_{n+1}}(-q)^{\ell(\sigma)}
	u_{1,\sigma(1)}u_{2,\sigma(2)}\dots u_{n+1,\sigma(n+1)}\label{eq:comm-t21}\\
	u_{i,j}^*&=&(-q)^{j-i}\left[\sum_{\sigma\in\mathscr{S}_{n}}(-q)^{\ell(\sigma)}
	u_{1,\widetilde{\sigma_j}(1)}u_{2,\widetilde{\sigma_j}(2)}\dots u_{i-1,\widetilde{\sigma_j}(i-1)}u_{i+1,\widetilde{\sigma_j}(i)}\dots u_{n+1,\widetilde{\sigma_j}(n)} \right], \label{eq:comm-t22}
	\end{IEEEeqnarray}
}
Here $(C({\rm SU}_q(n+1))$ is the unital universal $C^*$-algebra generated by $\{u_{i,j}:1\leq i,j\leq n+1\}$ satisfying  \ref{eq:comm-t1} to \ref{eq:comm-t4} and \ref{eq:comm-t21} and \ref{eq:comm-t22}. It has a dense-*-subalgebra $\mathcal{O}({\rm SU}_q(n+1))$. Also $\mathcal{O}({\rm SU}_q(n+1))$ is a Hopf-*-algebra with the comultiplication $\Delta_q$, counit $\varepsilon$ and antipode $S$ satisfying \ref{eq:comm-t9}, \ref{eq:comm-t11} and  \ref{eq:comm-t13}. We also know that $C({\rm SU}_q(n+1))$ is a type-I $C^*$-algebra.
Consider the matrix
\begin{align}V=\begin{pmatrix}u_{1,1}&u_{1,2}&\cdots&u_{1,n+1}\\u_{2,1}&u_{2,2}&\cdots&u_{2,n+1}\\\vdots&\vdots&\ddots&\vdots \\u_{n+1,1}&u_{n+1,2}&\cdots&u_{n+1,n+1}\end{pmatrix}.\end{align}
Then $(C({\rm SU}_q(n+1)),V)$ is a compact matrix pseudogroup.

The $C^*$ homomorphism $\varphi_{q,n}:C({\rm SU}_q(n+1))\longrightarrow C({\rm U}_q(n))$ defined by
 \begin{align}
\varphi_{q,n}(u_{i,j})=\left\{ \begin{matrix}
u_{i,j}&\text{ if }1\leq i,j \leq n\\
\mathscr{D}_q^{-1}&\text{ if }i=n+1,j=n+1\\
0&\text{ otherwise }
\end{matrix} \right.
\end{align}
is also a quantum group homomorphism from ${\rm SU}_q(n+1)$ to ${\rm U}_q(n)$ and hence ${\rm U}_q(n)$ is a subgroup of ${\rm SU}_q(n+1)$.

The $C^*$ homomorphism $\psi_{q,n}:C({\rm U}_q(n))\longrightarrow C({\rm SU}_q(n))$ defined by
\begin{align}
\psi_{q,n}(u_{i,j})&=u_{i,j}\\
\psi_{q,n}(\mathscr{D}_q^{-1})&=1
\end{align}
is also a quantum group homomorphism from ${\rm U}_q(n)$ to ${\rm SU}_q(n)$ and hence ${\rm SU}_q(n)$ is a subgroup of ${\rm U}_q(n)$.

Next let us briefly recall the irreducible representations of the
$C^{*}$-algebra $C(SU_q(n+1))$. The Weyl group for $SU_q(n+1)$ is isomorphic
to the permutation group $\mathscr{S}_{n+1}$ on $n+1$ symbols. Denote by
$s_i$ the transposition $(i,i+1)$. Then $\{s_{1},s_{2},\ldots,s_{n}\}$ form a
set of generators for $\mathscr{S}_{n+1}$. For $a,b\in\mathbb{N}$, $a\leq
b$, denote by $s_{[a,b]}$ the product $s_{b}s_{b-1}\ldots s_{a}$. Let
$\omega=s_{[a_{1},b_{1}]}s_{[a_{2},b_{2}]}\ldots s_{[a_{k},b_{k}]}$, where
$1\leq b_{1}<b_{2}<\ldots < b_{k}\leq n$. Then $\omega$ is a reduced word
in $\mathscr{S}_{n+1}$.

Let $S$  be the left shift operator on $\ell^{2}(\mathbb{N})$:
\[
Se_n=\begin{cases}
       e_{n-1}& \text{if } n\geq 1,\cr
       0 & \text{if }n=0.
	  \end{cases}
\]
Denote by $\psi_{s_k}^{(q)}$ the following representation of $C(SU_q(n+1))$ on
$\ell^{2}(\mathbb{N})$:
\begin{equation}\label{eq:irr-rep-1}
\psi_{s_k}^{(q)}(u_{i,j}^{})=\begin{cases}
                   S\sqrt{I-q^{2N}} &\text{if }i=j=k,\cr
                  \sqrt{I-q^{2N}}S^{*} & \text{if } i=j=k+1,\cr
                   -q^{N+1} &  \text{if } i=k, j=k+1,\cr
                    q^{N}   &  \text{if }i=k+1, j=k,\cr
                    \delta_{i,j}I & \text{otherwise}.
					  \end{cases}
\end{equation}
For a reduced word $\omega=s_{i_1}s_{i_2}\ldots
s_{i_k}\in\mathscr{S}_{n+1}$, define $\psi_{\omega}^{(q)}$ to be
$\psi_{s_{i_1}}^{(q)}\ast\psi_{s_{i_2}}^{(q)}\ast\ldots\ast\psi_{s_{i_k}}^{
(q)}$. Here, for two representations $\phi$ and $\psi$, $\phi\ast\psi$
denote the representation $(\phi\otimes\psi)\Delta_{q}$.

Next, let $\lambda\equiv(\lambda_{1},\ldots,\lambda_{n})\in (S^1)^{n}$.
Define
\begin{equation}\label{eq:irr-rep-2}
	\mychi_{\lambda}(u_{i,j}^{})=
	\begin{cases}
            \lambda_{i}\delta_{i,j} &  \text{if }i=1,\cr
            \bar{\lambda}_{n} \delta_{i,j} &  \text{if }i=n+1,\cr
            \bar{\lambda}_{i-1}\lambda_{i}\delta_{i,j} &  \text{otherwise}.
	\end{cases}
\end{equation}
It is well-known (Theorem 6.2.7, page~121, \cite{KorSoi-1998ab}) that for any
reduced word $\omega\in\mathfrak{S}_{n+1}$ and a tuple $\lambda\equiv
(\lambda_{1},\ldots,\lambda_{n})\in (S^1)^{n}$, the representation
\begin{equation}\label{eq:Aq(n)-irred}
  \psi_{\lambda,\omega}^{(q)}:=\mychi_{\lambda}\ast \psi_{\omega}^{(q)}
\end{equation}
is an irreducible representation of $C(SU_q(n+1))$, and these give all the irreducible representations of $C(SU_q(n+1))$.
\begin{theorem}
	For any representation $\pi$ of $C(U_q(n))$, $\pi\circ \varphi_{q,n}$ is a representation of $C(SU_q(n+1))$.
	
	Moreover, if $\pi$ is irreducible then $\pi\circ \varphi_{q,n}$ is also irreducible.
\end{theorem}
\begin{theorem}\label{q:condition}
For any representation $\varrho$ of $C(SU_q(n+1))$ on $\mathcal{H}$ with $\varrho(u_{n+1,j})=0$ for $j=1,2,...,n$, then there exist a representation $\widetilde{\varrho}$ of $C(U_q(n))$ such that $\varrho=\widetilde{\varrho}\circ \varphi_{q,n}$.
\end{theorem}
{\bf Proof:} Let $Z_{i,j}=\varrho(u_{i,j})$. Then $Z_{n+1,j}=0$ for $j=1,2,\cdots, n$
Then for $1 \leq i \leq n$, we have
{\allowdisplaybreaks
	\begin{IEEEeqnarray*}{rCll}
	Z_{i,n+1}^*&=&(-q)^{n+1-i}\left[\sum_{\sigma\in\mathscr{S}_{n}}(-q)^{\ell(\sigma)}
	Z_{1,\widetilde{\sigma_{n+1}}(1)}Z_{2,\widetilde{\sigma_{n+1}}(2)}\dots Z_{i-1,\widetilde{\sigma_{n+1}}(i-1)} Z_{i+1,\widetilde{\sigma_{n+1}}(i+1)}\dots Z_{n+1,\widetilde{\sigma_{n+1}}(n)} \right] \\&=&(-q)^{n+1-i}\left[\sum_{\sigma\in\mathscr{S}_{n}}(-q)^{\ell(\sigma)}
	Z_{1,\sigma(1)}Z_{2,\sigma(2)}\dots Z_{i-1,\sigma(i-1)}Z_{i+1,\sigma(i+1)}\dots Z_{n+1,\sigma(n)} \right]\\&=& 0 .
	\end{IEEEeqnarray*}
}
Therefore $Z_{i,n+1}=0$ for all $i=1,2,\dot,n$.\\
For $1\leq i,j\leq n$, we have
\begin{enumerate}
	\item  {\allowdisplaybreaks
		\begin{IEEEeqnarray*}{rCll}
		Z_{i,j}Z_{n+1,n+1} - Z_{n+1,n+1}Z_{i,j} &=& (q-q^{-1})Z_{i,n+1}Z_{n+1,j}\\&=& 0 .
		\end{IEEEeqnarray*}
	}
	
	\item  {\allowdisplaybreaks
		\begin{IEEEeqnarray*}{rCll}
		1&=&\sum_{\sigma\in\mathscr{S}_{n+1}}(-q)^{\ell(\sigma)}
		Z_{1,\sigma(1)}Z_{2,\sigma(2)}\dots Z_{n+1,\sigma(n+1)}\\
		&=&\sum_{\substack{\sigma\in\mathscr{S}_{n+1}\\\sigma(n+1)=n+1}}(-q)^{\ell(\sigma)}
		Z_{1,\sigma(1)}Z_{2,\sigma(2)}\dots Z_{n+1,\sigma(n+1)}\\
		&+&\sum_{\substack{\sigma\in\mathscr{S}_{n+1}\\\sigma(n+1)<n+1}}(-q)^{\ell(\sigma)}
		Z_{1,\sigma(1)}Z_{2,\sigma(2)}\dots Z_{n+1,\sigma(n+1)}\\
		&=&\sum_{\sigma\in\mathscr{S}_{n}}(-q)^{\ell(\sigma)}
		Z_{1,\sigma(1)}Z_{2,\sigma(2)}\dots Z_{n,\sigma(n)}Z_{n+1,n+1}+0\\
		&=&Z_{n+1,n+1}\sum_{\sigma\in\mathscr{S}_{n}}(-q)^{\ell(\sigma)}
		Z_{1,\sigma(1)}Z_{2,\sigma(2)}\dots Z_{n,\sigma(n)}
		\end{IEEEeqnarray*}
	}
\item  {\allowdisplaybreaks
	\begin{IEEEeqnarray*}{rCll}
	Z_{n+1,n+1}^*&=&(-q)^{j-i}\left[\sum_{\sigma\in\mathscr{S}_{n}}(-q)^{\ell(\sigma)}
	Z_{1,\widetilde{\sigma_{n+1}}(1)}Z_{2,\widetilde{\sigma_{n+1}}(2)}\dots Z_{n,\widetilde{\sigma_{n+1}}(n)} \right]\\&=&(-q)^{j-i}\left[\sum_{\sigma\in\mathscr{S}_{n}}(-q)^{\ell(\sigma)}
	Z_{1,\sigma(1)}Z_{2,\sigma(2)}\dots Z_{n,\sigma(n)} \right]
	\end{IEEEeqnarray*}
}
	\item  {\allowdisplaybreaks
	\begin{IEEEeqnarray*}{rCll}
	Z_{i,j}^*&=&(-q)^{j-i}\left[\sum_{\sigma\in\mathscr{S}_{n}}(-q)^{\ell(\sigma)}
	Z_{1,\widetilde{\sigma_j}(1)}Z_{2,\widetilde{\sigma_j}(2)}\dots Z_{i-1,\widetilde{\sigma_j}(i-1)}Z_{i+1,\widetilde{\sigma_j}(i)}\dots Z_{n+1,\widetilde{\sigma_j}(n)} \right]\\
	&=&(-q)^{j-i}\left[\sum_{\substack{\sigma\in\mathscr{S}_{n}\\\widetilde{\sigma_j}(n)=n+1}}(-q)^{\ell(\sigma)}
	Z_{1,\widetilde{\sigma_j}(1)}Z_{2,\widetilde{\sigma_j}(2)}\dots Z_{i-1,\widetilde{\sigma_j}(i-1)}Z_{i+1,\widetilde{\sigma_j}(i)}\dots Z_{n+1,\widetilde{\sigma_j}(n)} \right]\\
	&+&(-q)^{j-i}\left[\sum_{\substack{\sigma\in\mathscr{S}_{n}\\\widetilde{\sigma_j}(n)<n+1}}
	Z_{1,\widetilde{\sigma_j}(1)}Z_{2,\widetilde{\sigma_j}(2)}\dots Z_{i-1,\widetilde{\sigma_j}(i-1)}Z_{i+1,\widetilde{\sigma_j}(i)}\dots Z_{n+1,\widetilde{\sigma_j}(n)} \right]\\
	&=&(-q)^{j-i}\left[\sum_{\substack{\sigma\in\mathscr{S}_{n}\\\widetilde{\sigma_j}(n)=n+1}}(-q)^{\ell(\sigma)}
	Z_{1,\widetilde{\sigma_j}(1)}Z_{2,\widetilde{\sigma_j}(2)}\dots Z_{i-1,\widetilde{\sigma_j}(i-1)}Z_{i+1,\widetilde{\sigma_j}(i)}\dots Z_{n,\widetilde{\sigma_j}(n-1)}Z_{n+1,n+1} \right]+0\\
	&=&(-q)^{j-i}Z_{n+1,n+1}\left[\sum_{\sigma\in\mathscr{S}_{n-1}}(-q)^{\ell(\sigma)}
	Z_{1,\widetilde{\sigma_j}(1)}Z_{2,\widetilde{\sigma_j}(2)}\dots Z_{i-1,\widetilde{\sigma_j}(i-1)}Z_{i+1,\widetilde{\sigma_j}(i)}\dots Z_{n,\widetilde{\sigma_j}(n-1)} \right]\\
	\end{IEEEeqnarray*}
}
\end{enumerate}

Take $\widetilde{\varrho}:C(U_q(n))\rightarrow\mathscr{L}(\mathcal{H},\mathcal{H})$ such that $\widetilde{\varrho}(u_{i,j})=Z_{i,j}$ and $\widetilde{\varrho}(\mathscr{D}_q^{-1})=Z_{n+1,n+1}$
\begin{theorem}\label{q:irreducible}
	For any
	reduced word $\omega\in\mathscr{S}_{n}$ and a tuple $\lambda\equiv
	(\lambda_{1},\ldots,\lambda_{n})\in (S^1)^{n}$, every irreducible representation  $\psi_{\lambda,\omega}^{(q)}$ of $C(SU_q(n+1))$ corresponds to an irreducible representation of $C(U_q(n))$ and these is the complete list.
\end{theorem}
{Proof :} Given irreducible representation $\widetilde{\varrho}$ on $C(U_q(n))$,  $\varrho:=\widetilde{\varrho}\circ \varphi_{q,n}$ is also irreducible with $\varrho(u_{n+1,j})=0$ for $j=1,2,\dots,n$. Therefore $\varrho$ is one of $\psi_{\lambda,\omega}^{(q)}$ where $\omega\in\mathscr{S}_{n+1}$ and $\lambda \in (S^1)^{n}$. $\psi_{\lambda,\omega}^{(q)}(u_{n+1,j})=0$ for $j=1,2,\dots,n$ implies that $s_n$ is not occured in the reduced word expression of $\omega$. Therefore $\omega\in\mathscr{S}_{n}$ as a subgroup of $\mathscr{S}_{n+1}$ generated by $s_1,s_2,\dots ,s_{n-1}$. Thus we denote the representation $\widetilde{\varrho}$ by $\widetilde{\psi}_{\lambda,\omega}^{(q)}$.
\section{The crystallised $C^{*}$-algebra $C({U}_{0,\mathbbm{1}}(n))$}
The following is the key observation in getting  the  commutation relations used to define the quantised function algebra at $q=0$.
\bppsn\label{prop:key-prop}
For any irreducible representation $\pi$ of $C(U_q(n))$ on a Hilbert space
$\mathcal{H}$, the norm limits $\lim_{q\to 0+}\pi(u_{i,j}(q))$ exist for all $1\leq i,j\leq n$ and the norm limits $\lim_{q\to 0+}\pi(\mathscr{D}_q^{-1})$ exist.

Moreover, for $i<j$, the norm limits
$\lim_{q\to 0+}(-q)^{i-j}\pi(u_{i,j}(q))$ exist.
\eppsn
\prf
Observe that if the above limits exist for two representations $\pi_{1}$
and $\pi_{2}$, then the limits also exist for the representation
$\pi_{1}\ast\pi_{2}$. This is immediate from the equality
\begin{align*}
	(\pi_{1}\ast\pi_{2})(u_{i,j}^{}(q))&=\sum_{k=1}^{n}\pi_{1}(u_{i,k}^{}(q))
	\otimes \pi_{2}(u_{k,j}^{}(q)).\\(\pi_{1}\ast\pi_{2})(\mathscr{D}_q^{-1})&=\pi_{1}(\mathscr{D}_q^{-1}) \otimes \pi_{2}(\mathscr{D}_q^{-1})
\end{align*}
Therefore the proof reduces to a simple verification of the existence of
the limits for the representations $\mychi_{\lambda}$ and $\psi_{s_{k}}$
using (\ref{eq:irr-rep-1}) and (\ref{eq:irr-rep-2}).
\qed

\brmrk
\begin{enumerate}
	\item
	From the second part of the result, it follows that for $i<j$, one has
	$\lim_{q\to 0+}\pi(u_{i,j}(q))=0$.
	\item
	The two statements in the above result can be combined into the following:
	\begin{quote}
		the limit $\lim_{q\to 0+}(-q)^{(i-j)\wedge 0}\pi(u_{i,j}(q))$ exists and is
		finite for each ireducible representation $\pi$ of $C(U_q(n))$.
	\end{quote}
\end{enumerate}
\ermrk

For an irreducible representation $\pi$ of $C(U_q(n))$, let us define
\begin{align}
	Z_{i,j}^{\pi} &:=
	\begin{cases}
		\lim_{q\to 0+}\pi(u_{i,j}^{}(q)) & \text{if } i\geq j,\\
		\lim_{q\to 0+}(-q)^{i-j}\pi(u_{i,j}^{}(q)) & \text{if } i < j.
	\end{cases}\label{eq:def-y},\\
	\mathscr{D}_{\pi}^{-1}&:=\lim_{q\to 0+}\pi(\mathscr{D}^{-1}_q)
\end{align}

\bppsn
For any irreducible representation $\pi$ of $C(U_q(n))$, the operators
$\mathscr{D}^{-1}\equiv \mathscr{D}^{-1}_{\pi}$ and $Z_{i,j}\equiv Z_{i,j}^{\pi}$ satisfy the following commutation relations:
{\allowdisplaybreaks
	\begin{IEEEeqnarray}{rCl}
		Z_{i,j}^{}Z_{i,l}^{} &=& 0 \qquad\qquad \qquad\quad \; 
		\text{if }j<l,\label{eq:an0-defrel-1}\\
		Z_{i,j}^{}Z_{k,j}^{} &=& 0 
		\qquad\qquad \qquad\quad \; \text{if }i<k,\label{eq:an0-defrel-2}\\
		Z_{i,l}^{}Z_{k,j}^{} - Z_{k,j}^{}Z_{i,l}^{} &=& 0 
		\qquad\qquad \qquad\quad \;  \text{if }i<k\text{ and }j<l.
		\label{eq:an0-defrel-3}\\
		Z_{i,l}^{}Z_{k,j}^{}  &=&0
		\qquad\qquad \quad\quad  \;
		\begin{cases}
			\text{if } i<k,\; j<l\\
			\text{and } \max\{i,j\}\geq \min\{k,l\}.
		\end{cases}\label{eq:an0-defrel-4}\\
		Z_{i,j}^{}Z_{k,l}^{} - Z_{k,l}^{}Z_{i,j}^{}&=& Z_{i,l}^{}Z_{k,j}^{}
		\qquad\quad \quad  
		\begin{cases}
			\text{if } i<k,\; j<l\\
			\text{and } \max\{i,j\}+1 = \min\{k,l\},
		\end{cases}\label{eq:an0-defrel-5}\\
		&&\nonumber\\
		Z_{i,j}^{}Z_{k,l}^{} - Z_{k,l}^{}Z_{i,j}^{}  &=& 0
		\qquad\qquad \quad\quad \; 
		\begin{cases}
			\text{if } i<k,\; j<l\\
			\text{and } \max\{i,j\}+1 < \min\{k,l\},
		\end{cases}\label{eq:an0-defrel-6}\\[1ex]
		\mathscr{D}^{-1}Z_{i,j}&=&Z_{i,j}\mathscr{D}^{-1}\\[1ex]
		\mathscr{D}^{-1}Z_{1,1}^{}Z_{2,2}^{}\ldots Z_{n,n}^{} &=& 1,\label{eq:an0-defrel-7}\\[1ex]
		Z_{i,j}^{}Z_{r,s}^{*} - Z_{r,s}^{*}Z_{i,j}^{} 
		&=& 0,\qquad\qquad \qquad\quad \;  \text{if }i\neq r\text{ and }j\neq s,
		\label{eq:an0-defrel-8}
	\end{IEEEeqnarray}
}
\begin{align}
	(\mathscr{D}^{-1})^*&=Z_{1,1}^{}Z_{2,2}^{}\ldots Z_{n,n}^{}\\
	Z_{r,s}^{*}
	&= \begin{cases}
		\mathscr{D}^{-1}(Z_{1,1}^{}\dots Z_{s-1,s-1}^{})(Z_{s,s+1}^{}Z_{s+1,s+2}^{}
		\dots Z_{r-1,r}^{})(Z_{r+1,r+1}^{}\dots Z_{n,n}^{})&\text{if } r>s,\\
		\mathscr{D}^{-1}(Z_{1,1}^{}\dots Z_{r-1,r-1}^{})(Z_{r+1,r}^{}Z_{r+2,r+1}^{}
		\dots Z_{s,s-1}^{})(Z_{s+1,s+1}^{}\dots Z_{n,n}^{}) &\text{if } r<s,\\
		\mathscr{D}^{-1}(Z_{1,1}^{}\dots Z_{s-1,s-1}^{})(Z_{s+1,s+1}^{}Z_{s+2,s+2}^{}
		\dots  Z_{n,n}^{})  &\text{if } r=s.
	\end{cases}
	\label{eq:an0-defrel-9}
\end{align}
\eppsn
\prf Relations are obtained from the relations given in Proposition 2.3, Remark 2.4, Proposition 2.5,Proposition 2.7 and Proposition 2.8 in \cite{giripal22} along with Theorem~\ref{q:condition}
\qed

\bthm
There is a universal $C^{*}$-algebra generated by elements $\{\mathscr{D}^{-1}_0\}\cup\{z_{i,j}^{}~:~1\leq
i,j\leq n\}$ satisfying the following relations:
\begin{IEEEeqnarray}{rClll}
	z_{i,j}^{}z_{i,l}^{} &=& 0 & \text{if }
	&j<l,\label{eq:comm-z1}\\
	z_{i,j}^{}z_{k,j}^{} &=& 0 & \text{if }
	&i<k,\label{eq:comm-z2}\\
	&&&&\nonumber\\
	z_{i,l}^{}z_{k,j}^{} - z_{k,j}^{}z_{i,l}^{} &=& 0 \quad
	& \text{if } &i<k\text{ and }j<l.\label{eq:comm-z4}\\
	&&&&\nonumber\\
	z_{i,l}^{}z_{k,j}^{}  &=&0 & \text{if }& i<k,\,j<l \text{ and }
	\max\{i,j\}\geq \min\{k,l\},\label{eq:comm-z3}\\
	&&&&\nonumber\\
	z_{i,j}^{}z_{k,l}^{} - z_{k,l}^{}z_{i,j}^{}  &=& 0 &\text{if }&i<k,\,j<l \text{ and }
	\max\{i,j\}+1 < \min\{k,l\},\label{eq:comm-z5}\\
	&&&&\nonumber\\
	z_{i,j}^{}z_{k,l}^{} - z_{k,l}^{}z_{i,j}^{}&=& z_{i,l}^{}z_{k,j}^{}\quad
	& \text{if }&i<k,\,j<l \text{ and }
	\max\{i,j\}+1= \min\{k,l\},\label{eq:comm-z6}\\
	&&&&\nonumber\\\mathscr{D}^{-1}_0z_{i,j}&=&z_{i,j}\mathscr{D}_0^{-1}\\
	\mathscr{D}_0^{-1}z_{1,1}^{}z_{2,2}^{}\ldots z_{n,n}^{} &=& 1,\label{eq:comm-z7a}\\
	&&&&\nonumber\\(\mathscr{D}_0^{-1})^*&=&z_{1,1}^{}z_{2,2}^{}\ldots z_{n,n}^{}&&\\
	\IEEEeqnarraymulticol{5}{l}{\hspace{-3em}z_{r,s}^{*}  =
		\begin{cases}
			\mathscr{D}_0^{-1}\left(z_{1,1}^{}\dots z_{s-1,s-1}^{}\right)\left(z_{s,s+1}^{}z_{s+1,s+2}^{}\dots
			z_{r-1,r}^{}\right)\left(z_{r+1,r+1}^{}\dots z_{n,n}^{}\right)&\text{if } r>s,\\
			\mathscr{D}_0^{-1}\left(z_{1,1}^{}\dots z_{r-1,r-1}^{}\right)\left(z_{r+1,r}^{}z_{r+2,r+1}^{}\dots
			z_{s,s-1}^{}\right)\left(z_{s+1,s+1}^{}\dots z_{n,n}^{}\right) &\text{if } r<s,\\
			\mathscr{D}_0^{-1}\left(z_{1,1}^{}\dots z_{s-1,s-1}^{}\right)\left(z_{s+1,s+1}^{}z_{s+2,s+2}^{}\dots
			z_{n,n}^{}\right)  &\text{if } r=s.
	\end{cases}}\label{eq:comm-z7}\\
	&&&&\nonumber\\
	\IEEEeqnarraymulticol{5}{l}{z_{i,j}^{*}z_{r,s}^{}  =  z_{r,s}^{}z_{i,j}^{*}, \qquad i\neq r,\; j\neq s.} \label{eq:comm-z8} 
\end{IEEEeqnarray}
\ethm
\prf
Let $\mathcal{H}$ be the Hilbert space $\ell^{2}(\mathbb{N})$.
Let $1\leq k\leq n$ and let
\[
\pi(z_{i,j}^{})=
\begin{cases}
	S &\text{if }i=j=k,\cr
	S^{*} & \text{if } i=j=k+1,\cr
	|e_{0}\rangle\,\langle e_{0}| &  \text{if } i=k,\;\; j=k+1,\cr
	|e_{0}\rangle\,\langle e_{0}|   &
	\text{if }i=k+1,\;\; j=k,\cr
	\delta_{i,j}I & \text{otherwise},
\end{cases}
\]
where $|e_{0}\rangle\,\langle e_{0}|$ is the projection onto the span of
$e_{0}$. Then $\pi$ gives a representation of the relations
(\ref{eq:comm-z1}--\ref{eq:comm-z8}). 

It follows from the relations (\ref{eq:comm-z5}--\ref{eq:comm-z8}) that
\begin{IEEEeqnarray}{rClCl}
	\sum_{k=1}^{j}z_{j,k}^{}z_{j,k}^{*} & = & 1 &=&\sum_{k=j}^{n}z_{k,j}^{*}z_{k,j}^{},\qquad 1\leq i\leq n+1.\label{eq:comm-z9}
\end{IEEEeqnarray}
Therefore we have $\|\pi(z_{i,j}^{})\|\leq 1$ for all $i\geq j$.
Using (\ref{eq:comm-z7}), one then concludes that 
$\|\pi(z_{i,j}^{})\|\leq 1$ for all $i<j$. Thus
$\|\pi(z_{i,j}^{})\|\leq 1$ for all $i,j$. 
The rest of the proof is now standard and follows from the fact that for any polynomial $a$ in the $z_{i,j}^{}$'s and $z_{i,j}^{*}$'s, there is a positive real $K$ such that $\|\pi(a)\|\leq K$ for any representation $\pi$ of the relations
(\ref{eq:comm-z1}--\ref{eq:comm-z8}).
\qed

The $C^{*}$-algebra in the above theorem is defined to be 
the crystallization of the  family of $C^{*}$-algebras 
$C(U_{q}(n))$. This will be denoted by $C(U_{0}(n))$.
The *-algebra given by the above set of relations is similarly defined as  the crystallization of the quantized algebra of regular functions $\mathcal{O}(U_{q}(n))$. We will denote this *-algebra by  $\mathcal{O}(U_{0}(n))$.

Let us define
\begin{align}
	\widetilde{\psi}_{\lambda,\omega}^{(0)}(z_{i,j}^{})&=
	\lim_{q\to 0+}(-q)^{\min\{i-j,0\}}
	\widetilde{\psi}_{\lambda,\omega}^{(q)}(u_{i,j}),\qquad
	i,j\in\{1,2,\ldots,n\}\\
	\widetilde{\psi}_{\lambda,\omega}^{(0)}(\mathscr{D}_0^{-1})&=\lim_{q\to 0+}
	\widetilde{\psi}_{\lambda,\omega}^{(q)}(\mathscr{D}_q^{-1})
\end{align}
for any $\omega\in\mathscr{S}_{n}$ and a tuple $\lambda\in (S^1)^{n}$.
Then $\widetilde{\psi}_{\lambda,\omega}^{(0)}$ is a $C^*$-representation of $C(U_{0}(n))$.

Let $\varphi_{0,n}:C({\rm SU}_0(n+1))\longrightarrow C({\rm U}_0(n))$ defined by
\begin{align}
	\varphi_{0,n}(u_{i,j})=\left\{ \begin{matrix}
		u_{i,j}&\text{ if }1\leq i,j \leq n\\
		\mathscr{D}_0^{-1}&\text{ if }i=n+1,j=n+1\\
		0&\text{ otherwise }
	\end{matrix} \right.
\end{align}
is C$^*$-homomorphism.

The similar argument of Theorem~\ref{q:irreducible} give us the following theorem.

\begin{theorem}\label{0:irreducible}
	For any
	reduced word $\omega\in\mathscr{S}_{n}$ and a tuple $\lambda\equiv
	(\lambda_{1},\ldots,\lambda_{n})\in (S^1)^{n}$, every irreducible representation  $\psi_{\lambda,\omega}^{(0)}$ of $C(SU_0(n+1))$ corresponds to an irreducible representation $\widehat{\psi}_{\lambda,\omega}^{(0)}$ of $C(U_0(n))$ and these is the complete list.
\end{theorem}
\begin{remark}
	We have $\widetilde{\psi}_{\lambda,\omega}^{(0)}=\widehat{\psi}_{\lambda,\omega}^{(0)}$.
\end{remark}
Therefore we have following theorems.
\begin{theorem}
	The C$^*$-algebra $C({\rm U}_0(n))$ is a Type-I $C^*$-algebra.
\end{theorem}

\begin{theorem}
	The map $\Delta:C({\rm U}_0(n))\to C({\rm U}_0(n)) \otimes C({\rm U}_0(n))$ given on the generators
	by
	\[
	\begin{matrix}\Delta(z_{i,j}^{})&=&{ \overset {max\{i,j\}} { \underset {k=min\{i,j\}} {\sum}}} z_{i,k}^{}\otimes z_{k,j}^{},\\
		\Delta(\mathscr{D}_0^{-1})&=&\mathscr{D}_0^{-1}\otimes \mathscr{D}_0^{-1}\end{matrix}
	\] 
	together with $\epsilon$ from $C({\rm U}_0(n))$ to $\mathbb{C}$ such that
	\[
	\begin{matrix}\epsilon(z_{i,j})&=&\delta_{i,j},\\
		\epsilon(\mathscr{D}_0^{-1})&=&1\end{matrix}
	\] 
	makes	$(C({\rm U}_0(n)),\Delta,\epsilon)$ a $C^{*}$-bialgebra.
\end{theorem}

\begin{theorem}
	$(C({\rm U}_0(n)),\Delta,\epsilon)$ given above is not a compact quantum group.
\end{theorem}

\section{ The irreducible representations of $C(U_{q,\Theta}(3))$}\label{sec:C-ast-algebra}
\begin{theorem}
	There exist a universal $C^*$-algebra $C(U_{q,\Theta}(n))$ generated by $\{\mathscr{D}^{-1}\}\cup\{V_{i,j}~:~1\leq i,j\leq n\}$ satisfying the following relations
	\begin{align}
		V_{i,j}V_{i,l}&=q\theta_{l,j}V_{i,l}V_{i,j}&&\text{ if }j<l&\forall i\\
		V_{i,j}V_{k,j}&=q\theta_{i,k}V_{k,j}V_{i,j}&&\text{ if }i<k&\forall j\\
		\theta_{l,j}V_{i,l}V_{k,j}&=\theta_{i,k}V_{k,j}V_{i,l}&&\text{ if }j<l,~i<k&\\
		\theta_{j,l}V_{i,j}V_{k,l}-\theta_{i,k}V_{k,l}V_{i,j}&=(q-\frac{1}{q})V_{i,l}V_{k,j}&&\text{ if }j<l,~i<k&\\1&=
		Det_q\mathscr{D}^{-1}
		\\V_{i,k}\mathscr{D}^{-1}&=\Big[\frac{\theta_{k,1}\theta_{k,2}\cdots \theta_{k,k-1}\theta_{k,k+1}\cdots \theta_{k,n}}{\theta_{i,1}\theta_{i,2}\cdots \theta_{i,i-1}\theta_{i,i+1}\cdots \theta_{i,n}}\big]\mathscr{D}^{-1}V_{i,k}\\
		V_{k,i}^*&=\Big[\frac{\theta_{k,n}\theta_{k,n-1}\cdots \theta_{k,k+1}}{\theta_{i,n}\theta_{i,n-1}\cdots \theta_{i,i+1}}\big](-q)^{i-k}\mathscr{D}^{-1}M_{k,i}
	\end{align}
	where $Det_q=\sum_{\sigma} \Big(\underset{\begin{matrix}x<y\\\sigma(x)>\sigma(y)\end{matrix}}{\prod}(-q~\theta_{{\sigma(y)},{\sigma(x)}})\Big)V_{{\sigma(1)},1}V_{{\sigma(2)},2}\cdots V_{{\sigma(n)},n}$ and\newline $M_{k,i}=\sum_{\sigma~:~\sigma(i)=k} \Big(\underset{\begin{matrix}x<y\\\sigma(x)>\sigma(y)\end{matrix}}{\prod}(-q~\theta_{{\sigma(y)},{\sigma(x)}})\Big)V_{{\sigma(1)},1}V_{{\sigma(2)},2}\cdots V_{{\sigma(i-1)},i-1} V_{{\sigma(i+1)},i+1}\cdots  V_{{\sigma(n)},n}$
\end{theorem}

\begin{theorem}
	For any irreducible representation $\pi$ of $C(U_{q,\Theta}(3))$ on a Hilbert space
	$\mathcal{H}$, the norm limits $\lim_{q\to 0+}\pi(V_{i,j}(q))$ exist for all $1\leq i,j\leq 3$ and the norm limits $\lim_{q\to 0+}\pi(\mathscr{D}_q^{-1})$ exist.
	
	Moreover, for $i<j$, the norm limits
	$\lim_{q\to 0+}(-q)^{i-j}\pi(u_{i,j}(q))$ exist.
\end{theorem}
Let

We now proceed to find the relations satisfied by the limiting operators.
For an irreducible representation $\pi$ of $A_{n}(q)$, let us define
\begin{align}
	Z_{i,j}^{\pi} &:=
	\begin{cases}
		\lim_{q\to 0+}\pi(u_{i,j}^{}(q)) & \text{if } i\geq j,\\
		\lim_{q\to 0+}(-q)^{i-j}\pi(u_{i,j}^{}(q)) & \text{if } i < j.
	\end{cases}\label{eq:def-y}
\end{align}

\begin{proposition}
	For any irreducible representation $\pi$ of $C(U_{q,\Theta}(3))$, the operators
	$Z_{i,j}\equiv Z_{i,j}^{\pi}$ satisfy the following commutation relations:
	\begin{IEEEeqnarray}{rClll}
		Z_{i,j}^{}Z_{i,l}^{} &=& 0 & \text{if}\quad
		&j<l,\label{eq:comm-y1}\\
		Z_{i,j}^{}Z_{k,j}^{} &=& 0 & \text{if}\quad
		&i<k,\label{eq:comm-y2}\\
		&&&&\nonumber\\
		Z_{i,l}^{}Z_{k,j}^{}  &=&0 & \text{if}\quad
		&\begin{cases}
			j<l\leq i<k,\\
			i<k\leq j<l.
		\end{cases}\label{eq:comm-y3}\\
		&&&&\nonumber\\
		\theta_{l,j}Z_{i,l}Z_{k,j}-\theta_{i,k}Z_{k,j}Z_{i,l} &=& 0 \quad
		& \text{if}\quad &i<k\text{ and }j<l.\label{eq:comm-y4}\\
		&&&&\nonumber\\
		\theta_{j,l}Z_{i,j}Z_{k,l}-\theta_{i,k}Z_{k,l}Z_{i,j}   &=& 0 &\text{if}\quad
		&\begin{cases}
			i<j<j+1<k<l,\\
			i<j<j+1<l\leq k,\\
			j\leq i<i+1<k<l,\\
			j\leq i<i+1<l\leq k,
		\end{cases}\label{eq:comm-y5}\\
		&&&&\nonumber\\
		\theta_{j,l}Z_{i,j}Z_{k,l}-\theta_{i,k}Z_{k,l}Z_{i,j} &=& Z_{i,l}^{}Z_{k,j}^{}\quad
		& \text{if}\quad &
		\begin{cases}
			i<j<j+1=k<l,\\
			i<j<j+1=l \leq k,\\
			j\leq i<i+1=k<l,\\
			j\leq i<i+1=l\leq k.
		\end{cases}\label{eq:comm-y6}
	\end{IEEEeqnarray}
\end{proposition}
\prf
The proof is a careful verification in each of the cases using the
relations (\ref{eq:comm-t1}--\ref{eq:comm-t4}) and
Proposition~\ref{prop:key-prop}. First observe that the $\pi(u_{i,j}^{})$'s
satisfy the same relations (\ref{eq:comm-t1}--\ref{eq:comm-t4}) as the
$u_{i,j}^{}$'s. Therefore the relations (\ref{eq:comm-y1}),
(\ref{eq:comm-y2}) and (\ref{eq:comm-y4}) follow from
(\ref{eq:comm-t1}--\ref{eq:comm-t3}). Similarly the relations in
(\ref{eq:comm-y3}) follow from (\ref{eq:comm-t4}).
Let us next prove the first relation in (\ref{eq:comm-y5}). Let $i<j<j+1<k<l$.
Note that in this case we have
\begin{IEEEeqnarray*}{rClrCl}
	Z_{i,j}^{} &=& \lim_{q\to 0+}(-q)^{i-j}\pi(u_{i,j}^{}(q)),\qquad &
	Z_{k,l}^{} &=& \lim_{q\to 0+}(-q)^{k-l}\pi(u_{k,l}^{}(q)),\\
	Z_{i,l}^{} &=& \lim_{q\to 0+}(-q)^{i-l}\pi(u_{i,l}^{}(q)),\quad &
	Z_{k,j}^{} &=& \lim_{q\to 0+}\pi(u_{k,j}^{}(q)).
\end{IEEEeqnarray*}
From (\ref{eq:comm-t4}), we have
\begin{IEEEeqnarray*}{rCl}
	\IEEEeqnarraymulticol{3}{l}{
		(-q)^{i-j}u_{i,j}^{}(q)(-q)^{k-l}u_{k,l}^{}(q) - (-q)^{k-l}u_{k,l}^{}(q)(-q)^{i-j}u_{i,j}^{}(q)}\\
	\qquad \qquad\qquad&=& (-q)^{i-j+k-l}(q-q^{-1})u_{i,l}^{}(q)u_{k,j}^{}(q)\\
	&=& (-q)^{k-j}(q-q^{-1})q^{i-l}u_{i,l}^{}(q)u_{k,j}^{}(q)\\
	&=& (-1)^{k-j}(q^{k-j+1}-q^{k-j-1})q^{i-l}u_{i,l}^{}(q)u_{k,j}^{}(q).
\end{IEEEeqnarray*}
Since $k-j-1>0$, it follows that
$Z_{i,j}^{}Z_{k,l}^{} - Z_{k,l}^{}Z_{i,j}^{}  = 0$.
Proofs of the remaining relations in (\ref{eq:comm-y5}) are similar.

Next we will prove the first relation in (\ref{eq:comm-y6}).
Let $i<j<j+1=k<l$. From (\ref{eq:comm-t4}), as before we have
\begin{IEEEeqnarray*}{rCl}
	\IEEEeqnarraymulticol{3}{l}{
		(-q)^{i-j}u_{i,j}^{}(q)(-q)^{k-l}u_{k,l}^{}(q) - (-q)^{k-l}u_{k,l}^{}(q)(-q)^{i-j}u_{i,j}^{}(q)}\\
	\qquad \qquad\qquad \qquad \qquad\qquad&=& (-1)^{k-j}(q^{k-j+1}-q^{k-j-1})q^{i-l}u_{i,l}^{}(q)u_{k,j}^{}(q).
\end{IEEEeqnarray*}
In this case, since $k-j=1$, we have
$Z_{i,j}^{}Z_{k,l}^{} - Z_{k,l}^{}Z_{i,j}^{}=
Z_{i,l}^{}Z_{k,j}^{}$. Proofs of the remaining relations are similar.
\qed

\begin{remark}
	The relations (\ref{eq:comm-y1}--\ref{eq:comm-y6}) above can be rewritten in a slightly more compact form as follows
	\begin{IEEEeqnarray}{rClll}
		Z_{i,j}^{}Z_{i,l}^{} &=& 0 & \text{if }
		&j<l,\label{eq:comm-w1}\\
		Z_{i,j}^{}Z_{k,j}^{} &=& 0 & \text{if }
		&i<k,\label{eq:comm-w2}\\
		&&&&\nonumber\\
	\theta_{l,j}Z_{i,l}Z_{k,j}-\theta_{i,k}Z_{k,j}Z_{i,l} &=& 0 \quad
		& \text{if } &i<k\text{ and }j<l.\label{eq:comm-w4}\\
		&&&&\nonumber\\
		Z_{i,l}^{}Z_{k,j}^{}  &=&0 & \text{if }& i<k,\,j<l \text{ and }
		(l\leq i\text{ or }k\leq j)\label{eq:comm-w3}\\
		&&&&\nonumber\\
		\theta_{j,l}Z_{i,j}Z_{k,l}-\theta_{i,k}Z_{k,l}Z_{i,j}  &=& 0 &\text{if }&i<k,\,j<l \text{ and }
		\max\{i,j\}+1 < \min\{k,l\},\label{eq:comm-w5}\\
		&&&&\nonumber\\
		\theta_{j,l}Z_{i,j}Z_{k,l}-\theta_{i,k}Z_{k,l}Z_{i,j}&=& Z_{i,l}^{}Z_{k,j}^{}\quad
		& \text{if }&i<k,\,j<l \text{ and }
		\max\{i,j\}+1= \min\{k,l\},\label{eq:comm-w6}
	\end{IEEEeqnarray}
\begin{align}
	Z_{i,k}\mathscr{D}^{-1}&=\Big[\frac{\theta_{k,1}\theta_{k,2}\cdots \theta_{k,k-1}\theta_{k,k+1}\cdots \theta_{k,n}}{\theta_{i,1}\theta_{i,2}\cdots \theta_{i,i-1}\theta_{i,i+1}\cdots \theta_{i,n}}\big]\mathscr{D}^{-1}Z_{i,k}\\
	Z_{k,i}^*&=\Big[\frac{\theta_{k,n}\theta_{k,n-1}\cdots \theta_{k,k+1}}{\theta_{i,n}\theta_{i,n-1}\cdots \theta_{i,i+1}}\big]\mathscr{D}^{-1}M_{k,i}
\end{align}

where $Det= Z_{1,1}^{} Z_{2,2}^{}\dots  Z_{n+1,n+1}$ and\newline $M_{k,i}= \begin{cases}
	Z_{1,1}^{}\dots Z_{s-1,s-1}^{}Z_{s,s+1}^{}Z_{s+1,s+2}^{}\dots
	Z_{r-1,r}^{}Z_{r+1,r+1}^{}\dots Z_{n+1,n+1}^{}&\text{if } r>s,\\
	Z_{1,1}^{}\dots Z_{r-1,r-1}^{}Z_{r+1,r}^{}Z_{r+2,r+1}^{}\dots
	Z_{s,s-1}^{}Z_{s+1,s+1}^{}\dots Z_{n+1,n+1}^{} &\text{if } r<s,\\
	Z_{1,1}^{}\dots Z_{s-1,s-1}^{}Z_{s+1,s+1}^{}Z_{s+2,s+2}^{}\dots
	Z_{n+1,n+1}^{}  &\text{if } r=s.
\end{cases}$	
\end{remark}

\begin{proposition}\label{ppsn:prod=1}
	For any irreducible representation $\pi$ of $C(U_{q,\Theta}(3))$, one has
	\begin{align}
		Z_{1,1}^{} Z_{2,2}^{}\dots  Z_{n+1,n+1}^{} &= \mathscr{D}.\label{eq:prod=1}
	\end{align}
\end{proposition}
\prf
From (\ref{eq:qdet=1}) one gets $\pi(D_{q})=I$ and the result follows by taking limit as $q\to 0+$. 
\qed

From (\ref{eq:comm-t6}), it follows that for any representation $\pi$ of
$A_{n}(q)$, one has
\begin{align}
	(\pi(u_{r,s}(q)))^{*} &= (-q)^{s-r}\pi(D_{q}^{r,s}).\label{eq:comm-ystar}
\end{align}
We will need the following lemma in the proof of the next proposition.
\begin{lemma} \label{lmma:perm}
	Let $1\leq s < r \leq n+1$. Let
	\[
	i_{k}=\begin{cases}
		k & \text{if } 1\leq k < r,\\
		k+1 &\text{if } r\leq k \leq n,
	\end{cases} \qquad
	j_{k}=\begin{cases}
		k & \text{if } 1\leq k < s,\\
		k+1 &\text{if } s\leq k \leq n,
	\end{cases}
	\]
	Let $\sigma\in\mathscr{S}_{n}$. Then
	\[
	\sum_{k: j_{\sigma(k)}>i_{k}}(j_{\sigma(k)}-i_{k})\geq r-s.
	\]
\end{lemma}
\prf
The required inequality follows from the following simple computation:
\begin{align*}
	\sum_{k: j_{\sigma(k)}>i_{k}}(j_{\sigma(k)}-i_{k})
	&\geq \sum_{k=1}^{n}(j_{\sigma(k)}-i_{k})\\
	&= \sum_{k=1}^{n}j_{\sigma(k)} -\sum_{k=1}^{n}i_{k}\\
	&= \left(\frac{(n+1)(n+2)}{2}-s\right)-\left(\frac{(n+1)(n+2)}{2}-r\right)\\
	&= r-s.
\end{align*}
\qed

\begin{proposition}
	For any irreducible representation $\pi$ of $A_{n}(q)$, one has
	\begin{align}
		Z_{r,s}^{*}
		&= \begin{cases}
			Z_{1,1}^{}\dots Z_{s-1,s-1}^{}Z_{s,s+1}^{}Z_{s+1,s+2}^{}\dots
			Z_{r-1,r}^{}Z_{r+1,r+1}^{}\dots Z_{n+1,n+1}^{}&\text{if } r>s,\\
			Z_{1,1}^{}\dots Z_{r-1,r-1}^{}Z_{r+1,r}^{}Z_{r+2,r+1}^{}\dots
			Z_{s,s-1}^{}Z_{s+1,s+1}^{}\dots Z_{n+1,n+1}^{} &\text{if } r<s,\\
			Z_{1,1}^{}\dots Z_{s-1,s-1}^{}Z_{s+1,s+1}^{}Z_{s+2,s+2}^{}\dots
			Z_{n+1,n+1}^{}  &\text{if } r=s.
		\end{cases}
	\end{align}
\end{proposition}
\prf
We will denote the operator $\pi(u_{i,j}(q))$ by
$Y_{i,j}^{\pi}\equiv Y_{i,j}^{\pi}(q)$ in this proof.
From equation~(\ref{eq:comm-ystar}), we get
\begin{align}
	(Y_{r,s}^{\pi})^{*} &=
	(-q)^{s-r}\sum_{\sigma\in\mathscr{S}_{n}}(-q)^{\ell(\sigma)}
	Y_{i_{1},j_{\sigma(1)}}^{\pi}\ldots
	Y_{i_{n},j_{\sigma(n)}}^{\pi}\\
	&= (-q)^{s-r}\sum_{\sigma\in\mathscr{S}_{n}}
	(-q)^{\ell(\sigma)}Y_{1,\widetilde{\sigma}(1)}^{\pi}\ldots
	Y_{r-1,\widetilde{\sigma}(r-1)}^{\pi}
	Y_{r+1,\widetilde{\sigma}(r+1)}^{\pi}\ldots
	Y_{n+1,\widetilde{\sigma}(n+1)}^{\pi},
\end{align}
where $i_{k}$ and $j_{k}$ are as in Lemma~\ref{lmma:perm} and
$\widetilde{\sigma}\in\mathscr{S}_{n+1}$ is the permutation that
takes $i_{k}\mapsto j_{\sigma(k)}$  for all $k\in\{1,2,\ldots,n\}$
and takes $r$ to $s$.

Now let us look at the case $r < s$ first. In this case, one has
\begin{IEEEeqnarray*}{rCl}
	(-q)^{r-s}(Y_{r,s}^{\pi})^{*} &=&
	\sum_{\sigma\in\mathscr{S}_{n}}
	(-q)^{\ell(\sigma)}Y_{1,\widetilde{\sigma}(1)}^{\pi}
	\ldots Y_{r-1,\widetilde{\sigma}(r-1)}^{\pi}
	Y_{r+1,\widetilde{\sigma}(r+1)}^{\pi}
	\ldots  Y_{n+1,\widetilde{\sigma}(n+1)}^{\pi}\\
	&=& Y_{1,1}^{\pi}Y_{2,2}^{\pi}\ldots Y_{r-1,r-1}^{\pi}Y_{r+1,r}^{\pi}
	\ldots Y_{s,s-1}^{\pi}Y_{s+1,s+1}^{\pi}\ldots Y_{n+1,n+1}^{\pi}\\
	& & {}+\sum_{\shortstack{$\scriptstyle \sigma\in\mathscr{S}_{n}$\\
			$\scriptstyle \sigma\neq id$}}
	(-q)^{\ell(\sigma)}Y_{1,\widetilde{\sigma}(1)}^{\pi}\ldots
	Y_{r-1,\widetilde{\sigma}(r-1)}^{\pi}
	Y_{r+1,\widetilde{\sigma}(r+1)}^{\pi}\ldots
	Y_{n+1,\widetilde{\sigma}(n+1)}^{\pi}.
\end{IEEEeqnarray*}
Taking limit as $q\to 0+$, one gets
\begin{align*}
	Z_{r,s}^{*} &=Z_{1,1}^{}\dots Z_{r-1,r-1}^{}Z_{r+1,r}^{}Z_{r+2,r+1}^{}\dots
	Z_{s,s-1}^{}Z_{s+1,s+1}^{}\dots Z_{n+1,n+1}^{}.
\end{align*}

For $r=s$, one has
\begin{IEEEeqnarray*}{rCl}
	(Y_{s,s}^{\pi})^{*} &=& \sum_{\sigma\in\mathscr{S}_{n}}(-q)^{\ell(\sigma)}
	Y_{1,\widetilde{\sigma}(1)}^{\pi}\ldots Y_{s-1,\widetilde{\sigma}(s-1)}^{\pi}
	Y_{s+1,\widetilde{\sigma}(s+1)}^{\pi}\ldots
	Y_{n+1,\widetilde{\sigma}(n+1)}^{\pi}\\
	&=& Y_{1,1}^{\pi}Y_{2,2}^{\pi}\ldots Y_{s-1,s-1}^{\pi}Y_{s+1,s+1}^{\pi}
	\ldots Y_{n+1,n+1}^{\pi}\\
	& & {}+\sum_{\shortstack{$\scriptstyle \sigma\in\mathscr{S}_{n}$\\
			$\scriptstyle \sigma\neq id$}}
	(-q)^{\ell(\sigma)}Y_{1,\widetilde{\sigma}(1)}^{\pi}\ldots
	Y_{s-1,\widetilde{\sigma}(s-1)}^{\pi}
	Y_{s+1,\widetilde{\sigma}(s+1)}^{\pi}\ldots
	Y_{n+1,\widetilde{\sigma}(n+1)}^{\pi}.
\end{IEEEeqnarray*}
Taking limit as $q\to 0+$, one gets
\begin{align*}
	Z_{s,s}^{*} &=Z_{1,1}^{}\dots Z_{s-1,s-1}^{}Z_{s+1,s+1}^{}Z_{s+2,s+2}^{}
	\dots Z_{n+1,n+1}^{}.
\end{align*}

For $r > s$,  one has
\begin{IEEEeqnarray*}{rCl}
	(Y_{r,s}^{\pi})^{*} &=& (-q)^{s-r}\sum_{\sigma\in\mathscr{S}_{n}}
	(-q)^{\ell(\sigma)}
	Y_{1,\widetilde{\sigma}(1)}^{\pi}\ldots Y_{r-1,\widetilde{\sigma}(r-1)}^{\pi}
	Y_{r+1,\widetilde{\sigma}(r+1)}^{\pi}\ldots
	Y_{n+1,\widetilde{\sigma}(n+1)}^{\pi}\\
	&=& (-q)^{s-r}Y_{1,1}^{\pi}Y_{2,2}^{\pi}\ldots
	Y_{s-1,s-1}^{\pi}Y_{s,s+1}^{\pi}
	\ldots Y_{r-1,r}^{\pi}Y_{r+1,r+1}^{\pi}\ldots Y_{n+1,n+1}^{\pi}\\
	& & {}+(-q)^{s-r}\sum_{\shortstack{$\scriptstyle \sigma\in\mathscr{S}_{n}$\\
			$\scriptstyle \sigma\neq id$}}
	(-q)^{\ell(\sigma)}Y_{1,\widetilde{\sigma}(1)}^{\pi}\ldots
	Y_{r-1,\widetilde{\sigma}(r-1)}^{\pi}
	Y_{r+1,\widetilde{\sigma}(r+1)}^{\pi}\ldots
	Y_{n+1,\widetilde{\sigma}(n+1)}^{\pi}.
\end{IEEEeqnarray*}
Taking limit as $q\to 0+$ and by Lemma~\ref{lmma:perm}, it follows that
\begin{align*}
	Z_{r,s}^{*} &=Z_{1,1}^{}\dots Z_{s-1,s-1}^{}Z_{s,s+1}^{}Z_{s+1,s+2}^{}\dots
	Z_{r-1,r}^{}Z_{r+1,r+1}^{}\dots Z_{n+1,n+1}^{}.
\end{align*}
This completes the proof.
\qed

\begin{proposition}
	For any irreducible representation $\pi$ of $A_{n}(q)$, the operators
	$Z_{i,j}^{}\equiv Z_{i,j}^{\pi}$ satisfy the following relations:
	\begin{equation}
		Z_{i,j}^{*}Z_{r,s}^{}  =  Z_{r,s}^{}Z_{i,j}^{*}, \qquad i\neq r,\; j\neq s.
		\label{eq:comm-y9}
	\end{equation}
\end{proposition}

\section{The crystallised $C^{*}$-algebra $C({U}_{0,\Theta}(3))$}
\begin{theorem}
	There exist a universal $C^*$-algebra $C(U_{0,\Theta}(3))$ generated by $\{\mathscr{D}^{-1}\}\cup\{V_{i,j}~:~1\leq i,j\leq n\}$ satisfying the following relations

\begin{IEEEeqnarray}{rClll}
	Z_{i,j}^{}Z_{i,l}^{} &=& 0 & \text{if }
	&j<l,\label{eq:comm-w1}\\
	Z_{i,j}^{}Z_{k,j}^{} &=& 0 & \text{if }
	&i<k,\label{eq:comm-w2}\\
	&&&&\nonumber\\
	\theta_{l,j}Z_{i,l}Z_{k,j}-\theta_{i,k}Z_{k,j}Z_{i,l} &=& 0 \quad
	& \text{if } &i<k\text{ and }j<l.\label{eq:comm-w4}\\
	&&&&\nonumber\\
	Z_{i,l}^{}Z_{k,j}^{}  &=&0 & \text{if }& i<k,\,j<l \text{ and }
	(l\leq i\text{ or }k\leq j)\label{eq:comm-w3}\\
	&&&&\nonumber\\
	\theta_{j,l}Z_{i,j}Z_{k,l}-\theta_{i,k}Z_{k,l}Z_{i,j}  &=& 0 &\text{if }&i<k,\,j<l \text{ and }
	\max\{i,j\}+1 < \min\{k,l\},\label{eq:comm-w5}\\
	&&&&\nonumber\\
	\theta_{j,l}Z_{i,j}Z_{k,l}-\theta_{i,k}Z_{k,l}Z_{i,j}&=& Z_{i,l}^{}Z_{k,j}^{}\quad
	& \text{if }&i<k,\,j<l \text{ and }
	\max\{i,j\}+1= \min\{k,l\},\label{eq:comm-w6}
\end{IEEEeqnarray}
\begin{align}
	Z_{i,k}\mathscr{D}^{-1}&=\Big[\frac{\theta_{k,1}\theta_{k,2}\cdots \theta_{k,k-1}\theta_{k,k+1}\cdots \theta_{k,n}}{\theta_{i,1}\theta_{i,2}\cdots \theta_{i,i-1}\theta_{i,i+1}\cdots \theta_{i,n}}\big]\mathscr{D}^{-1}Z_{i,k}\\
	Z_{k,i}^*&=\Big[\frac{\theta_{k,n}\theta_{k,n-1}\cdots \theta_{k,k+1}}{\theta_{i,n}\theta_{i,n-1}\cdots \theta_{i,i+1}}\big]\mathscr{D}^{-1}M_{k,i}\\\theta_{s,i} V^*_{sj}V_{ir}&=\theta_{j,r} V_{i,r}V_{s,j}^* &\text{ if }i\neq s,~j\neq r
\end{align}

where $Det= Z_{1,1}^{} Z_{2,2}^{}\dots  Z_{n+1,n+1}$ and\newline $M_{k,i}= \begin{cases}
	Z_{1,1}^{}\dots Z_{s-1,s-1}^{}Z_{s,s+1}^{}Z_{s+1,s+2}^{}\dots
	Z_{r-1,r}^{}Z_{r+1,r+1}^{}\dots Z_{n+1,n+1}^{}&\text{if } r>s,\\
	Z_{1,1}^{}\dots Z_{r-1,r-1}^{}Z_{r+1,r}^{}Z_{r+2,r+1}^{}\dots
	Z_{s,s-1}^{}Z_{s+1,s+1}^{}\dots Z_{n+1,n+1}^{} &\text{if } r<s,\\
	Z_{1,1}^{}\dots Z_{s-1,s-1}^{}Z_{s+1,s+1}^{}Z_{s+2,s+2}^{}\dots
	Z_{n+1,n+1}^{}  &\text{if } r=s.
\end{cases}$
\end{theorem}
So we already have the irreducible representations of the $C^*$-algebra. We need to see it all.

\section*{Acknowledgments}
The author would like to thank the Indian Institute of Technology Bombay for supporting this work through a Post Doc position.


\end{document}